\documentclass[12pt,reqno]{amsart}

\usepackage{amsmath, amsthm, amssymb}
\usepackage{amsfonts}
\usepackage{bm,mathrsfs}
\usepackage{enumitem}
\usepackage{hyperref}
\usepackage[dvips]{epsfig}
\usepackage{graphicx}
\usepackage[english]{babel}
\usepackage{mathrsfs}
\usepackage{thmtools}
\theoremstyle{plain}

\usepackage[backgroundcolor=white, bordercolor=blue,
linecolor=blue]{todonotes}

\usepackage{dsfont}
\usepackage{bbm}

\newtheorem{theorem}{Theorem}[section]

\newtheorem{lem}{Lemma}[section]
\newtheorem{prop}{Proposition}[section]

\hypersetup{
    colorlinks=true,
    citecolor=green,
    filecolor=green,
    linkcolor=blue,
    urlcolor=black
}

\numberwithin{equation}{section}

\allowdisplaybreaks

\begin{document}
\title[\tiny{Isoperimetric inequality for the eigenvalue of a generalized Monge-Ampère equation}]{Isoperimetric inequality for the eigenvalue of a generalized Monge-Ampère equation}
\author{Yuxiao Yan}
\author{Zhongkai Yu}
\author{Feida Jiang$^*$}
\address{School of Mathematics and Shing-Tung Yau Center of Southeast University, Southeast University, Nanjing 211189, P. R. China}
\email{\url{yan_yuxiao@seu.edu.cn}}

\address{School of Mathematics and Shing-Tung Yau Center of Southeast University, Southeast University, Nanjing 211189, P. R. China}
\email{\url{yuzhongkai@seu.edu.cn}}

\address{School of Mathematics and Shing-Tung Yau Center of Southeast University, Southeast University, Nanjing 211189, P.R. China; \newblock Shanghai Institute for Mathematics and Interdisciplinary Sciences, Shanghai 200433, P. R. China}
\email{\url{jiangfeida@seu.edu.cn}}

\date{\today}
	\thanks{*Corresponding author}



\begin{abstract}
We consider the eigenvalue problem for a class of generalized Monge–Ampère equations given by
\begin{equation*}\label{general MA eigen}
\begin{cases}
(u^\star)^k\det D^2u = \lambda|u|^{n+k} &\text{ in }\Omega\\
u = 0 &\text{ on }\partial\Omega,
\end{cases}
\end{equation*}
and prove the isoperimetric inequality for the eigenvalue when $k>0$, which implies that among all the smooth, bounded and uniformly convex domains containing the origin in $\mathbb{R}^n$ and having a fixed positive volume, the ball centered at the origin has the largest eigenvalue. We also provide a counterexample to the isoperimetric inequality in the case $-n<k\le -1$. 
\end{abstract}

\maketitle

\section{Introduction}
The eigenvalue problem associated with the classical Monge‑Ampère equation on a smooth, bounded and uniformly convex domain $\Omega\subset\mathbb R^n$ was originally studied by Lions \cite{Lions}. In his work, he considered the eigenvalue problem
\begin{equation*}\label{classical MA eigen}
\begin{cases}
\det D^2u = \lambda|u|^n &\text{ in }\Omega\\
u = 0 &\text{ on }\partial\Omega,
\end{cases}
\end{equation*}
and established the existence of a unique eigenvalue, together with eigenfunctions that are unique up to positive scalar multiples. Based on the energy functional introduced by Bakelman \cite{Bakelman1,Bakelman2}, Tso further investigated this class of problems \cite{Tso}. For any sufficiently smooth, bounded and uniformly convex domain $\Omega$, he obtained the following variational characterization for the Monge‑Ampère eigenvalue:
\begin{equation*}\label{classical variational character}
\lambda(\Omega)=\inf\left\{ \frac{\int_{\Omega} (-u)\det D^2 u~dx}{\int_{\Omega}(-u)^{n+1}~dx}: u\in C^{0,1}(\overline{\Omega})\cap C^2(\Omega)~\text{is nonzero, convex in }
\Omega,~u\vert_{\partial\Omega}=0\right\}.
\end{equation*}
The regularity of the Monge‑Ampère eigenfunction was completely solved by Le and Savin \cite{Le-Savin}. They showed that the eigenfunction belongs to $C^\infty(\overline{\Omega})$ when $\Omega$ is smooth, bounded and uniformly convex. Le also comprehensively investigated the Monge‑Ampère eigenvalue problem on a general convex domain $\Omega$ \cite{Le2,Le1}. He proved that there exists a unique eigenvalue, together with an eigenfunction $u\in C^{0,1}(\overline{\Omega})\cap C^\infty(\Omega)$ which is unique up to positive scalar multiples.

Inequalities with respect to the Monge‑Ampère eigenvalue have been widely investigated. Salani proved the Brunn-Minkowski inequality for the Monge-Ampère eigenvalue \cite{Salani}. For $C_+^2$ bounded uniformly convex domains $\Omega_0$ and $\Omega_1$, he showed that
\begin{equation}\label{uniBM}
\lambda(\Omega_\alpha)^{-\frac1 {2n}}\ge (1-\alpha)\lambda(\Omega_0)^{-\frac1{2n}}+\alpha \lambda(\Omega_1)^{-\frac1{2n}}, 
\end{equation}
where $\alpha\in[0,1]$, and $\Omega_\alpha=(1-\alpha) \Omega_0+\alpha \Omega_1$. Le further proved that for any bounded convex domain, inequality \eqref{uniBM} is also valid \cite{Le3}. In addition, equality holds in \eqref{uniBM} if and only if $\Omega_0$ and $\Omega_1$ are homothetic. Another significant result is the isoperimetric inequality for eigenvalue, which was established by Brandolini, Nitsch and Trombetti \cite{Brandolini-Nitsch-Trombetti}. They showed that for smooth, bounded and strictly convex domain $\Omega$, the eigenvalue $\lambda(\Omega)$ satisfies
\[
\lambda(\Omega)\le \lambda(E_\Omega),
\]
where $E_\Omega$ denotes the ellipsoid with the same volume as $\Omega$. Clearly due to affine invariance, all ellipsoids with the same volume have the same Monge-Ampère eigenvalue. Moreover, Le generalized the isoperimetric inequality above to the class containing all bounded open convex sets \cite{Le1}.

Tong and Yau \cite{Tong-Yau} recently considered the eigenvalue problem for a class of generalized Monge-Ampère equations
\begin{equation}\label{general MA eigen}
\begin{cases}
(u^\star)^k\det D^2u = \lambda|u|^{n+k} &\text{ in }\Omega\\
u = 0 &\text{ on }\partial\Omega,
\end{cases}
\end{equation}
where $k>-n$, $\Omega\subset \mathbb{R}^n$ is a smooth, bounded and strictly convex domain containing the origin as its interior point, and the function
\[
u^\star(x)=x\cdot Du(x)-u(x)
\]
is the Legendre transform of $u$ evaluated at the point $Du(x)$. The equation \eqref{general MA eigen} arises from the study of affine spheres \cite{Chen-Huang,Klartag}, and is related to the construction of complete Calabi-Yau metrics \cite{Collins-Li}. Tong and Yau discovered a class of variational functionals of \eqref{general MA eigen}
\begin{equation*}
    H_{n+k}(u)=\frac1{n+k+1}\int_{\Omega}(-u)(u^\star)^k\det D^2u(x)~dx.
\end{equation*}
They also showed \eqref{general MA eigen} admits a unique eigenvalue and a unique eigenfunction up to positive scalar multiples, and the eigenfunction lies in $C^{2,\alpha}(\overline{\Omega})\cap C^\infty(\Omega)$. Naturally, the variational structure of the generalized Monge-Ampère operator $(u^\star)^k\det D^2u$ gives a characterization of the eigenvalue:
\begin{equation}\label{general variational character}
\lambda_k(\Omega)=\inf\left\{ \frac{\int_{\Omega} (-u)(u^\star)^k\det D^2u~dx}{\int_{\Omega}(-u)^{n+k+1}~dx}: u\in C^\infty(\overline{\Omega}),~D^2u>0\text{ in }
 \Omega,\text{ and }u\vert_{\partial\Omega}=0\right\}.
\end{equation}
Here we use $\lambda_k(\Omega)$ to denote the unique eigenvalue of \eqref{general MA eigen}. Moreover, the eigenfunction is the minimizer of the functional in \eqref{general variational character}. 

Recently, Yan and Jiang proved that the eigenvalue of \eqref{general MA eigen} satisfies the $L_p$ Brunn-Minkowski inequality \cite{Yan-Jiang}. They showed that when $k\ge 0$, the following inequality holds for all $\alpha\in[0,1]$ and smooth, bounded and strictly convex domains $\Omega_0$ and $\Omega_1$ containing $0$ as interior points:
\begin{equation}\label{Lp BM}
    \lambda_k(\Omega_\alpha)^{-\frac{k+1}{2n}}\ge (1-\alpha)\lambda_k(\Omega_0)^{-\frac{k+1}{2n}}+\alpha\lambda_k(\Omega_1)^{-\frac{k+1}{2n}},
\end{equation}
where $\Omega_\alpha=(1-\alpha)\Omega_0+_{(k+1)}\alpha\Omega_1$ is the $L_p$ Minkowski sum of $\Omega_0$ and $\Omega_1$. This inequality \eqref{Lp BM} generalizes the classical Brunn–Minkowski inequality \eqref{uniBM}.

Our main results are the following Theorem \ref{main result} and Theorem \ref{main result 2}. 
\begin{theorem}\label{main result}
    Let $n\ge 2$ and $k>0$. For any smooth, bounded and uniformly convex domain $\Omega$ containing $0$ as its interior point, the eigenvalue satisfies
    \begin{equation}\label{iso}
    \lambda_k(\Omega)\le \lambda_k(B_\Omega),
    \end{equation}
    where $B_\Omega$ is the open ball in $\mathbb{R}^n$ centered at the origin with the same volume as $\Omega$. Moreover, equality holds in \eqref{iso} if and only if $\Omega$ is an ellipsoid centered at the origin.
\end{theorem}

When $k=0$, the inequality \eqref{iso} is exactly the isoperimetric inequality for the classical Monge-Ampère eigenvalue proved by Brandolini, Nitsch and Trombett, and equality holds if and only if $\Omega$ is an ellipsoid \cite{Brandolini-Nitsch-Trombetti}. We will prove \eqref{iso} separately for three cases: $0<k<1$, $k=1$, and $k>1$. The linear case $k=1$ is easy to prove, the proof for the sublinear case $0<k<1$ relies on applying Jensen’s inequality to the Rayleigh quotient functional in \eqref{general variational character}, and the proof for the superlinear case $k>1$ needs a 
Blaschke–Santaló type inequality.

\begin{theorem}\label{main result 2}
Let $n\ge 2$ and $-n<k\le -1$. There exists a family of domains $\Omega_\epsilon\in\mathcal{E}$, such that 
\begin{equation}\label{contain}
(-\frac\epsilon 2,\frac12)^n\subset\Omega_\epsilon\subset(-\epsilon,1)^n,
\end{equation}
and
\[
\lambda_k(\Omega_\epsilon)\to\infty\quad\text{as }\epsilon\to0.
\]
\end{theorem}
Theorem \ref{main result 2} implies that the isoperimetric inequality does not hold for the case $-n<k\le -1$. In fact, if the inequality is valid, then $\lambda_k(\Omega_\epsilon)\le\lambda_k(B_{\Omega_\epsilon})$. Note that 
\[
\lambda_k(B_{\Omega_\epsilon})=\left(\frac{\omega_n}{|\Omega_\epsilon|}\right)^2\lambda_k(B_1)\le\left(\frac{\omega_n}{2^{-n}}\right)^2\lambda_k(B_1)<\infty,
\]
which is a contradiction.

This paper is organized as follows. In Section \ref{pre}, we recall some basic concepts in convex geometry, especially the Blaschke–Santaló inequality. We prove a weighted Blaschke–Santaló type inequality that will be used in the proof of isoperimetric inequality for the case $k>1$. We also investigate some properties of our equation \eqref{general MA eigen}, including the affine invariance, a change of variables formula, and an approximation lemma in this section, which will be used repeatedly in the subsequent proofs. In Section \ref{sublinear and linear}, we prove the isoperimetric inequality for sublinear and linear case. In Section \ref{superlinearsection}, we prove the isoperimetric inequality for superlinear case. Finally in Section \ref{Proof of Theorem 1.2}, we construct the concrete counterexample for the case $-n<k\le-1$.

\section{Preliminaries}\label{pre}

\subsection{Blaschke–Santaló type inequality}
We will recall some basic definitions in convex geometry. We say $K\subset \mathbb{R}^n$ is a convex body if $K$ is a nonempty, compact and convex subset. Let $\mathcal{K}^n$ be the class of convex bodies in $\mathbb{R}^n$. For $K\in\mathcal{K}^n$, its support function is defined to be
\[
h_K(u)=\sup\limits_{x\in K}~x\cdot u, \quad u\in\mathbb{R}^{n}.
\]
The polar set of $K$ is 
\[
K^\circ=\{y\in\mathbb{R}^n:~x\cdot y\le 1 \text{ for all }x\in K\}.
\]
We also define the polar set of a nonempty, bounded and convex open subset $\Omega\subset\mathbb{R}^n$:
\[
\Omega^\circ=\{y\in\mathbb{R}^n:~x\cdot y<1\text{ for all }x\in\Omega\}.
\]
For $K\in\mathcal{K}^n$ containing $0$, its Minkowski gauge is defined to be
\[
\rho_K(x)=\inf\{t>0:~x\in tK\},\quad x\in\mathbb{R}^n.
\]

The relationship between support function and Minkowski gauge is as follows. If $K\in\mathcal{K}^n$ contains $0$, then 
\begin{equation}\label{relation}
\rho_K=h_{K^\circ}.
\end{equation}

If $K\in \mathcal{K}^n$ is a smooth $n$ dimensional convex body containing $0$ and $f$ is integrable on $K$, then we have the polar coordinate formula
\begin{equation}\label{polar}
    \int_K f~dx=\int_{\partial K}\int_0^1 f(r\theta)r^{n-1}~drd\sigma_K(\theta).
\end{equation}
Here $d\sigma_K=\left \langle \theta,\nu_K(\theta) \right \rangle d\mathcal{H}^{n-1}(\theta)$, and $\nu_K$ is the unit outward normal vector of $K$. By divergence theorem, we observe that
\[
\int_{\partial K}d\sigma_K(\theta)=n|K|.
\]

As noted by Santaló \cite{Santalo}, for any $n$-dimensional $K\in\mathcal{K}^n$, there exists a unique point $s\in\operatorname{int}K$, such that
\[
|(K-s)^\circ|\le|(K-z)^\circ|,\quad \text{for all }z\in K.
\]
This point is called the Santaló point of $K$. The minimum property of $s$ implies that
\[
\int_{\mathbb{S}^{n-1}}h_{K-s}(\theta)^{-n-1}\theta~d\theta=0,
\]
or, equivalently, that
\[
\int_{\mathbb{S}^{n-1}}\rho_{(K-s)^\circ}(\theta)^{-n-1}\theta~d\theta=0.
\]
We also have
\[
\int_{(K-s)^\circ}\eta~d\eta=\int_{\mathbb{S}^{n-1}}\int_0^{\frac1{\rho_{(K-s)^\circ}(\theta)}}r\theta\cdot r^{n-1}drd\theta=\frac1{n+1}\int_{\mathbb{S}^{n-1}}\rho_{(K-s)^\circ}(\theta)^{-n-1}\theta~d\theta=0.
\]
The volume product of a convex body and its polar body is a significant quantity. The famous Blaschke–Santaló inequality gives an upper bound of the volume product \cite{Petty,Santalo}.
\begin{lem}[Blaschke–Santaló inequality]\label{Blaschke–Santaló inequality}
    Let $K\subset\mathbb{R}^n$ be an $n$-dimensional convex body, and $s$ be the Santaló point of $K$. Then
    \begin{equation}\label{volume product}
    |K||(K-s)^\circ|\le \omega_n^2,
    \end{equation}
    where $\omega_n$ is the volume of the $n$-dimensional unit ball. Equality in \eqref{volume product} holds if and only if $K$ is an ellipsoid.

    Furthermore, if we assume $K=-K$, then
    \begin{equation}\label{symmetric volume product}
        |K||K^\circ|\le \omega_n^2,
    \end{equation}
    and equality in \eqref{symmetric volume product} holds if and only if $K$ is an ellipsoid centered at the origin.
\end{lem}

The following proposition is a weighted Blaschke–Santaló type inequality, which plays an important role in the proof of the isoperimetric inequality for the case $k>1$.
\begin{prop}[Weighted Blaschke–Santaló type inequality]\label{Weighted Blaschke–Santaló type inequality}
    Let $K\subset \mathbb{R}^n$ be an $n$-dimensional convex body containing $0$ as its interior point. For $\alpha\ge 0$ and $a\in\operatorname{int}K$, define
    \[
    \Phi_\alpha(K,a)=\int_{(K-a)^\circ}(1+a\cdot \eta)^\alpha~d\eta,\quad M_\alpha(K)=\inf_{a\in\mathrm{int}~K}\Phi_\alpha(K,a).
    \]
    Then
    \begin{equation}\label{weighted Blaschke–Santaló}
    |K|M_\alpha(K)\le \omega_n^2,
    \end{equation}
    and equality in \eqref{weighted Blaschke–Santaló} holds if $K$ is an ellipsoid centered at the origin.

    Furthermore, if we assume $K=-K$, then equality in \eqref{weighted Blaschke–Santaló} holds if and only if $K$ is an ellipsoid centered at the origin.
\end{prop}
\begin{proof}
    Consider the coordinate transformation
    \begin{equation}\label{projection transformation}
    \eta=\frac{z}{1-a\cdot z},\quad z\in K^\circ.
    \end{equation}
    It is easy to check this is a diffeomorphism between $K^\circ$ and $(K-a)^\circ$. Then $\Phi_\alpha(K,a)$ can be written as
    \begin{equation}\label{new form}
    \Phi_\alpha(K,a)=\int_{K^\circ}(1-a\cdot z)^{-n-\alpha-1}~dz.
    \end{equation}
    Differentiate $\Phi_\alpha(K,a)$ with respect to $a$:
    \[
    \frac{\partial}{\partial a_i}\Phi_\alpha(K,a)=(n+\alpha+1)\int_{K^\circ}(1-a\cdot z)^{-n-\alpha-2}z_i~dz,
    \]
    \[
    \frac{\partial^2}{\partial a_i\partial a_j}\Phi_\alpha(K,a)=(n+\alpha+1)(n+\alpha+2)\int_{K^\circ}(1-a\cdot z)^{-n-\alpha-3}z_iz_j~dz.
    \]
    This implies that $\Phi_\alpha(K,\cdot)$ is a strictly convex function in $\operatorname{int}K$.

    We claim that $\Phi_\alpha(K,\cdot)|_{\partial K}=\infty$. In fact, for any $a_0\in \partial K$ , we can find $z_0\in \partial K^\circ$ such that $a_0\cdot z_0=1$. Let $\{a_j\}\subset \mathrm{int}~K$ be any sequence with $a_j\to a_0$, and set $\epsilon_j=1-a_j\cdot z_0$. By convexity we have $B_{r_0}\subset K^\circ$ for sufficiently small $r_0>0$. Define a ball $S_j=(1-\epsilon_j)z_0+\epsilon_j B_{r_0/2}$, which is contained in $K^\circ$. If $z\in S_j$, then $z=(1-\epsilon_j)z_0+\epsilon_j w$ for some $w\in B_{r_0/2}$, which implies that
    \begin{align*}
    1-a_j\cdot z&=1-(1-\epsilon_j)a_j\cdot z_0-\epsilon_ja_j\cdot w \\
    &=1-(1-\epsilon_j)^2-\epsilon_j(a_j\cdot w)\\
    &=\epsilon_j(2-\epsilon_j-a_j\cdot w)\\
    &\le C\epsilon_j.
    \end{align*}
    if $r_0>0$ is small enough. Hence, we deduce
    \begin{align*}
    \Phi_\alpha(K,a_j)&=\int_{K^\circ}(1-a_j\cdot z)^{-n-\alpha-1}~dz\\
    &\ge \int_{S_j}(C\epsilon_j)^{-n-\alpha-1}~dz\\
    &=C^{-n-\alpha-1}2^{-n}r_0^n\omega_n\epsilon_j^{-\alpha-1}.
    \end{align*}
    This finishes the proof of our claim. Since $\Phi_\alpha(K,\cdot)$ is strictly convex in $\operatorname{int}K$ and blows up on the boundary of $K$, the minimum of $\Phi_\alpha(K,\cdot)$ must be attained at a unique point in the interior of $K$.

    We first prove \eqref{weighted Blaschke–Santaló} for all nonnegative integers. Let $s$ be the Santaló point of $K$, so
    \[
    |K||(K-s)^\circ|\le \omega_n^2,\text{ and } \int_{(K-s)^\circ}\eta~d\eta=0.
    \]
    Obviously we have
    \[
    |K|M_0(K)\le |K|\Phi_0(K,s)=|K|\int_{(K-s)^\circ}d\eta=|K||(K-s)^\circ|\le \omega_n^2.
    \]
    Let $m\ge 1$ be an integer, and $a_{m-1}$ be the minimizer of $\Phi_{m-1}(K,\cdot)$. Then the gradient of $\Phi_{m-1}(K,\cdot)$ at $a_{m-1}$ must be $0$, that is,
    \[
    \int_{K^\circ}(1-a_{m-1}\cdot z)^{-n-m-1}z~dz=0.
    \]
    The inverse transformation of \eqref{projection transformation} gives
    \begin{equation}\label{fermat}
    \int_{(K-a_{m-1})^\circ}(1+a_{m-1}\cdot \eta)^{n-1}\eta~d\eta=0.
    \end{equation}
    Taking the inner product with $a_{m-1}$ in \eqref{fermat} yields
    \[
    \Phi_m(K,a_{m-1})=\Phi_{m-1}(K,a_{m-1}).
    \]
    Thus we obtain $M_m(K)\le M_{m-1}(K)$, which implies \eqref{weighted Blaschke–Santaló} for all integers by induction.

    Now let $\alpha>0$ be not an integer, and $m$ be a nonnegative integer such that $m<\alpha<m+1$. Write 
    \[
    \theta=\alpha-m,\ p_m=n+m+1,\ p_{m+1}=n+m+2,\ p_\alpha=(1-\theta)p_m+\theta p_{m+1}.
    \]
    Let $a_m$ and $a_{m+1}$ be the minimizers of $\Phi_m(K,\cdot)$ and $\Phi_{m+1}(K,\cdot)$ respectively. Set
    \[
    a_\alpha=\frac{(1-\theta)p_ma_m+\theta p_{m+1}a_{m+1}}{p_\alpha}\in \operatorname{int}K.
    \]
    By Young's inequality we can deduce that for any $z\in K^\circ$,
    \begin{align*}
        1-a_\alpha\cdot z&=\frac{(1-\theta)p_m(1-a_m\cdot z)+\theta p_{m+1}(1-a_{m+1}\cdot z)}{p_\alpha}\\
        &\ge (1-a_m\cdot z)^{\frac{(1-\theta)p_m}{p_\alpha}}(1-a_{m+1}\cdot z)^\frac{\theta p_{m+1}}{p_\alpha}.
    \end{align*}
    Therefore,
    \begin{align*}
    |K|M_\alpha(K)&=|K|\inf_{a\in\operatorname{int}K}\int_{K^\circ}(1-a\cdot z)^{-n-\alpha-1}~dz\\
    &\le |K|\int_{K^\circ}(1-a_\alpha\cdot z)^{-n-\alpha-1}~dz\\
    &=|K|\int_{K^\circ}(1-a_\alpha\cdot z)^{-p_\alpha}~dz\\
    &\le |K|\int_{K^\circ}(1-a_m\cdot z)^{-(1-\theta)p_m}(1-a_{m+1}\cdot z)^{-\theta p_{m+1}}~dz\\
    &\le |K|\left(\int_{K^\circ}(1-a_m\cdot z)^{-p_m}~dz\right)^{1-\theta}\left(\int_{K^\circ}(1-a_{m+1}\cdot z)^{-p_{m+1}}~dz\right)^\theta\\
    &=(|K|M_m(K))^{1-\theta}(|K|M_{m+1}(K))^\theta\\
    &\le \omega_n^2,
    \end{align*}
    which finishes the proof of \eqref{weighted Blaschke–Santaló}.

    Next, we analyze the equality condition. If $K$ is an ellipsoid centered at $0$, then
    \[
    \Phi_\alpha(K,a)=\int_{K^\circ}(1-a\cdot z)^{-n-\alpha-1}~dz=\int_{K^\circ}(1+a\cdot z)^{-n-\alpha-1}~dz=\Phi_\alpha(K,-a)\quad \text{for all } a\in\operatorname{int}K.
    \]
    Since $\Phi_\alpha(K,\cdot)$ is also a strictly convex function blowing up on the boundary, the minimizer of $\Phi_\alpha(K,\cdot)$ is $0$. Thus,
    \[
    M_\alpha(K)=\Phi_\alpha(K,0)=|K^\circ|,
    \]
    and the equality in \eqref{weighted Blaschke–Santaló} holds by Lemma \ref{Blaschke–Santaló inequality}.

    Now if we assume $K$ satisfies $K=-K$ and $|K|M_\alpha(K)=\omega_n^2$. By the previous argument we have $|K||K^\circ|=\omega_n^2$, so $K$ is an ellipsoid centered at $0$ by Lemma \ref{Blaschke–Santaló inequality}.
\end{proof}

\subsection{Monge-Ampère equation}
From now on, let $n\ge2$ be an integer and $k>-n$ be a real number. Define the class of domains
\[
\mathcal{E}=\{\Omega\subset \mathbb{R}^n:~\Omega \text{ is smooth, bounded and uniformly convex, satisfying $0\in \Omega$}\},
\]
and the class of admissible functions
\[
\mathcal{C}_0(\Omega)=\{w\in C^\infty(\overline{\Omega}):~D^2w>0\text{ in }\Omega,\ w\vert_{\partial\Omega}=0 \}.
\]

Consider the eigenvalue problem for the following Monge-Ampère equation
\begin{equation}\label{general MA eigen new}
\begin{cases}
(u^\star)^k\det D^2u = \lambda|u|^{n+k} &\text{ in }\Omega\\
u = 0 &\text{ on }\partial\Omega,
\end{cases}
\end{equation}
which is investigated by Tong and Yau \cite{Tong-Yau}. They proved the following result.
\begin{prop}\label{Tong Yau}
    There exists a nonzero $u\in C^{2,\alpha}(\overline{\Omega})\cap C^\infty(\Omega)$ which is a solution to \eqref{general MA eigen new} for $\lambda=\lambda_k(\Omega)$, where
    \begin{equation}
    \lambda_k(\Omega)=\inf\left\{ \frac{\int_{\Omega} (-u)(u^\star)^k\det D^2u~dx}{\int_{\Omega}(-u)^{n+k+1}~dx}: u\in C^\infty(\overline{\Omega}),~D^2u>0\text{ in }
 \Omega,~\text{and }u\vert_{\partial\Omega}=0\right\}.
    \end{equation}
    Moreover, if $(\lambda',u')$ is another pair of such solution, then $\lambda=\lambda'$ and there exists $c>0$ such that $u=cu'$.
\end{prop}

For simplicity, denote
\[
Q_k^\Omega(w)=\frac{\int_{\Omega} (-w)(w^\star)^k\det D^2w~dx}{\int_{\Omega}(-w)^{n+k+1}~dx}\quad \text{for }w\in\mathcal{C}_0(\Omega).
\]

In particular, we can show that the eigenfunction on a ball must be radial.
\begin{lem}\label{radial}
    If $u$ is the eigenfunction of \eqref{general MA eigen new} with $\Omega=B_1$, then $u=\phi(\lvert\cdot\rvert)$ on $\overline{B}_1$.
\end{lem}
\begin{proof}
For each $\rho\in\mathrm{SO}(n)$, let $v(x)=u(\rho x)$. Since $u$ satisfies
\[
(u^\star)^k\det D^2u=\lambda_k(B_1)(-u)^{n+k}\quad\text{in } B_1.
\]
Direct computation implies that
\[
(v^\star)^k\det D^2v=\lambda_k(B_1)(-v)^{n+k}\quad\text{in } B_1.
\]
By uniqueness of the eigenfunction, there exists $c_\rho>0$ such that $v=c_\rho u$. We also have $u(0)=v(0)=c_\rho u(0)$, which implies that $c_\rho=1$.
\end{proof}

We will analyze the affine invariance of the eigenvalue. Define
\[
F_k(\Omega)=|\Omega|^2\lambda_k(\Omega).
\]
For $\Omega\in\mathcal{E}$, define $B_\Omega$ to be the ball centered at the origin with the same volume as $\Omega$.
\begin{prop}[Affine invariance]\label{Affine invariance}
    For $\Omega\in\mathcal{E}$ and an invertible linear transformation $A$ in $\mathbb{R}^n$, let $\Omega_A=A(\Omega)$. Then $\Omega_A\in\mathcal{E}$, and 
    \[
    \lambda_k(\Omega_A)=|\det A|^{-2}\lambda_k(\Omega),
    \]
    or, equivalently,
    \[
    |\Omega_A|^2\lambda_k(\Omega_A)=|\Omega|^2\lambda_k(\Omega).
    \]
\end{prop}
\begin{proof}
    Clearly $\Omega_A$ is smooth, bounded, and contains the origin. For any $y_1,y_2\in \partial\Omega_A$, we can find $x_1,x_2\in\partial\Omega$ such that $y_1=Ax_1, y_2=Ax_2$. Since $\Omega$ is uniformly convex, there exists $\rho>0$ such that $\operatorname{dist}(\frac{x_1+x_2}{2},\partial\Omega)\ge \rho|x_1-x_2|^2$. Thus,
    \begin{align*}
        \operatorname{dist}(\frac{y_1+y_2}2,\partial\Omega_A)&=\inf_{z\in\partial\Omega_A}|\frac{y_1+y_2}2-z|=\inf_{x\in\partial\Omega}|A(\frac{x_1+x_2}2)-Ax|\\
        &\ge \frac{1}{\left \| A^{-1} \right \| }\operatorname{dist}(\frac{x_1+x_2}2,\partial\Omega)\ge \frac{\rho}{\left \| A^{-1} \right \|}|x_1-x_2|^2\\
        &\ge \frac{\rho}{\left \| A^{-1} \right \| \left \| A \right \|^2}|y_1-y_2|^2,
    \end{align*}
    which implies that $\Omega_A$ is uniformly convex.

    Consider a transformation $T_A: \mathcal{C}_0(\Omega)\to \mathcal{C}_0(\Omega_A),~(T_Aw)(y)=w(A^{-1}y)$. Then we obtain
    \begin{align*}
        Q_k^{\Omega_A}(T_Aw)&=\frac{\int_{\Omega_A}(-w(A^{-1}y))(w^\star(A^{-1}y))^k\det D^2(T_Aw)(y)~dy}{\int_{\Omega_A}(-w(A^{-1}y))^{n+k+1}~dy}\\
        &=\frac{\int_\Omega (-w)(w^\star)^k\det D^2w(\det A)^{-2}|\det A|~dx}{\int_\Omega (-w)^{n+k+1}|\det A|~dx}\\
        &=|\det A|^{-2}Q_k^\Omega(w).
    \end{align*}
    Since $T_A$ is a bijection, taking the infimum over $w\in \mathcal{C}_0(\Omega)$ in the above formula yields
    \[
    \lambda_k(\Omega_A)=|\det A|^{-2}\lambda_k(\Omega).
    \]
\end{proof}

The following proposition converts the weighted Monge-Ampère quotient $Q_k^\Omega(w)$ into a polar integral.
\begin{prop}\label{polar transformation}
    Suppose $\Omega\in\mathcal{E}$, and $w\in C^\infty(\overline{\Omega})$ is strictly convex in $\Omega$ satisfying $w|_{\partial\Omega}=0$. Set
    \begin{equation}\label{f circ}
    f=-w,\quad \Psi_w=\frac{Dw}{w^\star},\quad f^\circ(y)=\inf_{x\in\Omega}\frac{1-x\cdot y}{f(x)}\text{ for }y\in \Omega^\circ.
    \end{equation}
    Then 
    \begin{equation}\label{polar integral}
    \int_\Omega(-w)(w^\star)^k\det D^2w~dx=\int_{\Omega^\circ}(f^\circ)^{-n-k-1}~dy.
    \end{equation}
\end{prop}
\begin{proof}
    We claim that $\Psi_w$ is a diffeomorphism from $\Omega$ to $\Omega^\circ$. For $x\in \Omega$, by the strict convexity of $w$ we have
    \[
    w(z)\ge w(x)+Dw(x)\cdot(z-x)\quad \text{for all }z\in\Omega.
    \]
    It follows that
    \[
    z\cdot \Psi_w(x)=\frac{z\cdot Dw(x)}{w^\star(x)}\le\frac{x\cdot Dw(x)-w(x)+w(z)}{w^\star(x)}<1\quad \text{for all }z\in\Omega,
    \]
    which implies that $\Psi_w(x)\in\Omega^\circ$. We directly compute the gradient of $\Psi_w$ to be
    \[
    D\Psi_w(x)=\frac1{w^\star(x)}(I_n-\frac{Dw(x)\otimes x}{w^\star(x)})D^2w(x),
    \]
    where $I_n$ is the identity matrix. The Jacobian of $\Psi_w$ follows to be
    \begin{equation}\label{Jacobi}
    \det D\Psi_w(x)=-\frac{w(x)\det D^2w(x)}{w^\star(x)^{n+1}}>0,\quad x\in\Omega.
    \end{equation}
    Thus $\Psi_w$ is a local diffeomorphism.

    We will prove $\Psi_w$ is a surjection. Fix $y\in \Omega^\circ$. Set 
    \[
    g_y(x)=\frac{1-x\cdot y}{f(x)},\ x\in \Omega.
    \]
    Since $\Omega^\circ$ is open, there exists $\delta_y>0$ such that
    \[
    1-z\cdot y\ge \delta_y\quad \text{for all }z\in\overline{\Omega}. 
    \]
    By assumption $f$ vanishes on $\partial\Omega$, so $g_y(x)\to\infty$ as $x\to\partial\Omega$. Hence $g_y$ attains its minimum at some point $x_y\in \Omega$. The gradient of $g_y$ at $x_y$ must be $0$, that is,
    \[
    Dg_y(x_y)=\frac{-yf(x_y)-(1-x_y\cdot y)Df(x_y)}{f(x_y)^2}=0,
    \]
    which implies that
    \[
    -yf(x_y)+(1-x_y\cdot y)Dw(x_y)=0.
    \]
    Therefore, easy computation yields
    \[
    y=\frac{Dw(x_y)}{w^\star(x_y)}=\Psi_w(x_y).
    \]

    We can also show that $\Psi_w$ is an injection. Suppose $x\in \Omega$ and let $y=\Psi_w(x)$. By the strict concavity of $f$,
    \begin{align}\label{in}
    f(z)&\le f(x)+Df(x)\cdot(z-x) \nonumber \\ 
    &=w^\star(x)-z\cdot Dw(x)\quad \text{for all }z\in\Omega,
    \end{align}
    in which equality holds if and only if $z=x$. Then \eqref{in} implies that
    \begin{equation}\label{inj}
    g_y(z)\ge \frac1{w^\star(x)}\quad \text{for all }z\in \Omega,
    \end{equation}
    and equality holds if and only if $z=x$. The inequality \eqref{inj} shows $x$ is the unique minimizer of $g_y$. Now if $x_1,x_2\in\Omega$ satisfy $\Psi_w(x_1)=\Psi_w(x_2)=y$, then $x_1,x_2$ are both minimizers of $g_y$. The uniqueness of the minimizer of $g_y$ yields $x_1=x_2$.
    
    Now we have proved $\Psi_w$ is a bijective local diffeomorphism from $\Omega$ to $\Omega^\circ$, so $\Psi_w$ is a diffeomorphism. The Jacobian \eqref{Jacobi} gives 
    \[
    dy=\frac{(-w(x))\det D^2w(x)}{(w^\star(x))^{n+1}}~dx,
    \]
    and \eqref{inj} gives
    \[
    f^\circ(y)=\frac1{w^\star(x)}.
    \]
    Hence we finally proved \eqref{polar integral}.
\end{proof}

In order to prove the isoperimetric inequality \eqref{iso}, it is necessary to transform an admissible function on $B_1$ to an admissible function on an arbitrary domain $\Omega\in\mathcal{E}$. We achieve this by radially scaling the function via the Minkowski gauge. However, since the Minkowski gauge is not smooth at the origin, we need to approximate the new function by admissible smooth functions, which can be substituted into the expression for the weighted Monge-Ampère quotient $Q_k^\Omega$.
\begin{prop}\label{gauge-radial transfer}
    For $\Omega\in\mathcal{E}$ and $a\in\Omega$, let $U=\Omega-a$. Suppose $w_B(\cdot)=\psi(\lvert\cdot\rvert)\in C^\infty(\overline{B}_1)$ satisfies $w_B=0$ on $\partial B_1$, and $D^2w_B>0$ on $\overline{B}_1$. Set
    \[
    h(r)=-\psi(r),\quad H(s)=\inf_{0\le r<1}\frac{1-rs}{h(r)} \text{ for }0\le s\le 1.
    \]
    Define $w(x)=\psi(\rho_U(x-a))$ for $x\in\Omega$. Then there exists $\{w_j\}\subset C^\infty(\overline{\Omega})$ and $\epsilon_j\searrow0$ satisfying $w_j=0$ on $\partial\Omega$, $D^2w_j>0$ in $\Omega$, and 
    \begin{equation}\label{wj}
    (1-\epsilon_j)(-w)\le -w_j\le (1+\epsilon_j)(-w)\quad \text{in }\Omega,
    \end{equation}
    \begin{equation}\label{wcircj}
    \frac{(-w)^\circ}{1+\epsilon_j}\le (-w_j)^\circ\le\frac{(-w)^\circ}{1-\epsilon_j}\quad \text{in }\Omega^\circ,
    \end{equation}
    such that
    \begin{equation}\label{sequence of admissible function}
    \lim_{j\to\infty}Q_k^\Omega(w_j)=\frac{\int_{U^\circ}(1+a\cdot \eta)^kH(\rho_{U^\circ}(\eta))^{-n-k-1}~d\eta}{n|U|\int_0^1h(r)^{n+k+1}r^{n-1}~dr}.
    \end{equation}
\end{prop}
\begin{proof}
    One can verify that $w\in C^{1,1}(B_\epsilon(a))\cap C^\infty(\Omega\setminus\{a\})$ for any sufficiently small $\epsilon>0$. Choose a ball $\overline{B}_{3R_0}(a)\subset\Omega$, and a smooth cut-off function $\chi$ satisfying $\chi=1$ in $B_{R_0}(a)$, $\chi=0$ outside $B_{2R_0}(a)$, and $0\le\chi\le1$ on $\Omega$. Let $\eta_\delta$ be the standard mollifier with support $B_\delta$. Set $v_\delta=w*\eta_\delta$, and we directly deduce $v_\delta\in C^\infty(\Omega_\delta)$, where $\Omega_\delta=\{x\in \Omega:~\operatorname{dist}(x,\partial\Omega)>\delta\}$. For sufficiently small $\delta>0$, we have $\overline{B}_{3R_0}(a)\subset\Omega_\delta$. Define
    \[
    w_\delta=w+\chi(v_\delta-w).
    \]
    Clearly $w_\delta=v_\delta$ in $B_{R_0}(a)$, and $w_\delta=w$ outside $B_{2R_0}(a)$. This implies that $w_\delta$ is smooth in $B_{R_0}(a)$ and outside $B_{2R_0}(a)$. Moreover, $w_\delta$ is also smooth on the annulus $B_{2R_0}(a)\setminus B_{R_0}(a)$ since each of $w,v_\delta,\chi$ is smooth on this annulus. Thus, we obtain $w_\delta\in C^\infty(\overline{\Omega})$. We also have $w_\delta=0$ on $\partial\Omega$.

    Next we will show that $D^2w_\delta>0$ in $\Omega$. Compute the Hessian of $w_B$:
    \[
    D^2w_B(x)=\frac{\psi'(|x|)}{|x|}I_n+\frac{|x|\psi''(|x|)-\psi'(|x|)}{|x|^3}x\otimes x.
    \]
    We observe that $\psi''(|x|)$ and $\frac{\psi'(|x|)}{|x|}$ are eigenvalues of $D^2w_B(x)$. Since $w_B$ is uniformly convex on $\overline{B}_1$, there exists a consant $m_\psi>0$ such that
    \begin{equation}\label{estimate for psi}
    \psi''(r)\ge m_\psi,\ \frac{\psi'(r)}r\ge m_\psi \quad \text{for all }0<r\le 1.
    \end{equation}
    Now let us compute the Hessian of $\rho_U^2/2$:
    \begin{equation}\label{hessian of rho square}
    D^2(\frac{\rho_U^2}2)=D\rho_U\otimes D\rho_U+\rho_UD^2\rho_U\quad \text{on }\mathbb{R}^n\setminus\{0\}.
    \end{equation}
    Since each term on the right-hand side of \eqref{hessian of rho square} is nonnegative definite, we deduce that $D^2(\rho_U^2/2)$ is nonnegative definite on $\mathbb{R}^n\setminus\{0\}$. We will show that $D^2(\rho_U^2/2)$ is positive definite on $\mathbb{R}^n\setminus\{0\}$. Suppose for contradiction that there exists $\xi\ne 0$ satisfying $\xi^TD^2(\rho_U^2/2)\xi=0$. Then we obtain
    \begin{equation}\label{contra}
    \xi\cdot D\rho_U=0 \text{ and }\xi^TD^2\rho_U \xi=0. 
    \end{equation}
    Let $S$ be a hypersurface given by
    \[
    S=\{x\in\mathbb{R}^n:~\rho_U(x)=\mathrm{const}>0\},
    \]
    which can be viewed as a dilation of $\partial U$. Fix $x\in S$, and introduce a new coordinate system $\{y_1,\dots,y_n\}$ with origin at $x$, such that $y_n$ is the direction of the outward normal vector of $S$ at $x$. Then $S$ can be expressed as the graph of a nonpositive concave function $g$ in a neighborhood of $x$:
    \[
    y_n=g(y_1,\dots,y_{n-1})
    \]
    with $g(0)=0,~Dg(0)=0$. Differentiate the equation $\rho_U(y,g(y))=\mathrm{const}$ successively with respect to $y_i,y_j$, and then at $y=0$ we obtain
    \begin{equation}\label{mx}
    \frac{\partial^2\rho_U}{\partial y_i\partial y_j}+\frac{\partial\rho_U}{\partial y_n}\frac{\partial^2g}{\partial y_i\partial y_j}=0.
    \end{equation}
        Observe that $\frac{\partial\rho_U}{\partial y_n}>0$. In addition, the uniform convexity of $U$ implies that $D^2g$ is negative definite at $y=0$. Therefore, \eqref{mx} shows that the matrix $\left(\frac{\partial^2\rho_U}{\partial y_i\partial y_j}\right)_{1\le i,j\le n-1}$ is positive definite at $x$, which implies that for any $\tau\ne 0$ in the tangent space of $S$ at $x$, we have 
    \[
    \sum_{i,j=1}^{n-1}\frac{\partial^2\rho_U}{\partial y_i\partial y_j}\tau_i\tau_j>0.
    \]
    Nevertheless, the first identity in \eqref{contra} reveals that $\xi$ belongs to the tangent space of $S$ at $x$, which contradicts the second identity in \eqref{contra}. Hence, we have proved that
    \begin{equation}\label{hessian of rho2}
    D^2(\frac{\rho_U^2}2)=D\rho_U\otimes D\rho_U+\rho_UD^2\rho_U>0\quad \text{on }\mathbb{R}^n\setminus\{0\}.
    \end{equation}
    By \eqref{estimate for psi}, \eqref{hessian of rho2}, we have for any $x\in\Omega\setminus\{a\}$,
    \begin{align*}
    D^2w(x)&=\psi''(\rho_U(x-a))D\rho_U\otimes D\rho_U(x-a)+\psi'(\rho_U(x-a))D^2\rho_U(x-a)\\
    &\ge m_\psi D\rho_U\otimes D\rho_U(x-a)+\rho_U(x-a)m_\psi D^2\rho_U(x-a)\\
    &=m_\psi D^2(\frac{\rho_U^2}{2})(x-a)\\
    &>0.
    \end{align*}
    Now on $\Omega\setminus B_{2R_0}(a)$, we have $D^2w_j=D^2w>0$. By $C^2$ convergence, for sufficiently small $\delta>0$ we have $D^2w_\delta>0$ on a neighborhood of the annulus $B_{2R_0}(a)\setminus B_{R_0}(a)$. Finally, for any $x\in B_{R_0}(a)$, the following identity holds in the distribution sense:
    \[
    D^2w_\delta(x)=\int_{\mathbb{R}^n} D^2w(y)\eta_\delta(x-y)~dy,
    \]
    which is positive definite by definition. Hence, we obtain
    \[
    D^2w_\delta>0\quad \text{in }\Omega.
    \]
    Select $\delta_j\searrow0$ and set $w_j=w_{\delta_j}$. Then \eqref{wj} is obviously valid since $w_j\to w$ uniformly in $\Omega$. We deduce from \eqref{wj} that 
    \[
    \frac1{1+\epsilon_j}\frac{1-x\cdot y}{-w(x)}\le \frac{1-x\cdot y}{-w_j(x)}\le \frac1{1-\epsilon_j}\frac{1-x\cdot y}{-w(x)} \quad \text{for }x\in \Omega.
    \]
    Taking the infimum over $x\in\Omega$ yields \eqref{wcircj}.

    Next we will prove \eqref{sequence of admissible function}. Write $f=-w$ and $f_j=-w_j$. By Proposition \ref{polar transformation}, we obtain
    \[
    Q_k^\Omega(w_j)=\frac{\int_{\Omega^\circ}(f_j^\circ)^{-n-k-1}~dy}{\int_\Omega f_j^{n+k+1}~dx}
    \]
    It follows from \eqref{wj} and \eqref{wcircj} that
    \begin{equation}\label{lim of Qk}
        \lim_{j\to\infty} Q_k^\Omega(w_j)=\frac{\int_{\Omega^\circ}(f^\circ)^{-n-k-1}~dy}{\int_{\Omega} f^{n+k+1}~dx}.
    \end{equation}
    Applying \eqref{polar} to the denominator in \eqref{lim of Qk} yields
    \begin{align}\label{denominator}
        \int_\Omega f(x)^{n+k+1}~dx&=\int_\Omega h(\rho_U(x-a))^{n+k+1}~dx \nonumber \\
        &=\int_U h(\rho_U(y))^{n+k+1}~dy \nonumber \\
        &=\left( \int_{\partial U} d\sigma_U(\theta) \right)\int_0^1h(r)^{n+k+1}r^{n-1}~dr \nonumber\\
        &=n|U|\int_0^1h(r)^{n+k+1}r^{n-1}~dr.
    \end{align}

    Recall that the transformation $\eta=\frac{y}{1-a\cdot y}$ is a diffeomorphism from $\Omega^\circ$ to $U^\circ$. Fix $y\in\Omega^\circ$ and set $\alpha=1-a\cdot y$. For any $x\in \Omega$, there exists $z\in\partial U$ and $0\le r<1$ such that $x=a+rz$. Then we have $\rho_U(x-a)=r$, $f(x)=h(r)$, and
    \[
    1-x\cdot y=1-(a+rz)\cdot y=\alpha(1-rz\cdot\eta),
    \]
    so
    \[
    \frac{1-x\cdot y}{f(x)}=\alpha\frac{1-rz\cdot \eta}{h(r)}.
    \]
    By \eqref{relation} we obtain
    \begin{align*}
        f^\circ(y)&=\inf_{x\in\Omega}\frac{1-x\cdot y}{f(x)}\\
        &=\alpha\inf_{0\le r<1}\inf_{z\in\partial U}\frac{1-rz\cdot\eta}{h(r)}\\
        &=\alpha\inf_{0\le r<1}\frac1{h(r)}(1-r\sup_{z\in\partial U}z\cdot\eta)\\
        &=\alpha\inf_{0\le r<1}\frac1{h(r)}(1-r\rho_{U^\circ}(\eta))\\
        &=\alpha H(\rho_{U^\circ}(\eta))\\
        &=\frac{H(\rho_{U^\circ}(\eta))}{1+a\cdot\eta}.
    \end{align*}
    Therefore, the numerator in \eqref{lim of Qk} is
    \begin{equation}\label{numerator}
        \int_{\Omega^\circ}(f^\circ)^{-n-k-1}~dy=\int_{U^\circ}(1+a\cdot \eta)^k H(\rho_{U^\circ}(\eta))^{-n-k-1}~d\eta.
    \end{equation}
    The conclusion \eqref{sequence of admissible function} follows from \eqref{lim of Qk}, \eqref{denominator} and \eqref{numerator}.
\end{proof}

We will prove another technical lemma, which says that the eigenfunction on $B_1$ can be approximated by smooth, radial, and uniformly convex functions on $B_1$ that vanish on the boundary.
\begin{lem}\label{approximate}
    Suppose $u=\phi(\lvert\cdot\rvert)\in C^2(\overline{B}_1)$ satisfies $u|_{\partial B_1}=0$ and $D^2u\ge0$ in $B_1$. Then there exists a sequence of radial functions $z_m=\psi_m(\lvert\cdot\rvert)\in C^\infty(\overline{B}_1)$ with $z_m|_{\partial B_1}=0$ and $D^2z_m>0$ on $\overline{B}_1$, such that $z_m\to u$ in $C^2(\overline{B}_1)$.
\end{lem}
\begin{proof}
    Since $u=\phi(\lvert\cdot\rvert)$ is radial, we have $\phi'(0)=0$. Thus we are allowed to extend $\phi$ evenly to a convex function $\tilde{\phi}\in C^2(\mathbb{R})$, which coincides with $\phi$ on $[0,1]$. Let $\eta_\epsilon$ be the standard mollifier whose support is $(-\epsilon,\epsilon)$, and define $\tilde{\phi}_\epsilon=\tilde{\phi}*\eta_\epsilon$. It is obvious that $\tilde{\phi}_\epsilon$ is an even, smooth and convex function on $[-1,1]$. Let $\phi_\epsilon(r)=\tilde{\phi}_\epsilon(r)$ for $r\in[0,1]$, and we have $\phi_\epsilon\to\phi$ in $C^2[0,1]$. Define
    \[
    \psi_\epsilon(r)=\phi_{\epsilon}(r)-\phi_{\epsilon}(1)+\epsilon(r^2-1),\quad r\in[0,1].
    \]
    One can verify that $\psi_\epsilon(1)=0$ and $\psi_\epsilon''\ge \epsilon>0$ on $\overline{B}_1$. Since $\phi_\epsilon(1)\to\phi(1)=0$ as $\epsilon\to 0$, we also have $\psi_\epsilon\to \phi$ in $C^2[0,1]$. Finally select $\epsilon_m\searrow0$ and define 
    \[
    z_m(x)=\psi_{\epsilon_m}(|x|),\quad x\in\overline{B}_1,
    \]
    which finishes our proof. 
\end{proof}

\section{The case $0<k\le 1$}\label{sublinear and linear}
We start to prove the isoperimetric inequality \eqref{iso} for $0<k<1$ and $k=1$ respectively.
\begin{theorem}[Isoperimetric inequality for $0<k<1$]\label{sublinear}
    If $0<k<1$ and $\Omega\in\mathcal{E}$, then
    \[
    \lambda_k(\Omega)\le\lambda_k(B_\Omega),
    \]
    where equality holds if and only if $\Omega$ is an ellipsoid centered at the origin.
\end{theorem}
\begin{proof}
    Let $a$ be the Santaló point of $\overline{\Omega}$, and $U=\Omega-a$. By Lemma \ref{radial}, let $u=\phi(\lvert\cdot\rvert)$ be the eigenfunction on $B_1$. By Lemma \ref{approximate}, we can find a sequence of functions $z_m=\psi_m(\lvert\cdot\rvert)\in C^\infty(\overline{B}_1)$ with $z_m|_{\partial B_1}=0$ and $D^2z_m>0$ on $\overline{B}_1$, such that $z_m\to u$ in $C^2(\overline{B}_1)$. The $C^2$ convergence implies that
    \begin{equation}\label{QkB1 tends to lambdakB1}
        \lim_{m\to\infty}Q_k^{B_1}(z_m)=\frac{\int_{B_1}(-u)(u^\star)^k\det D^2u~dx}{\int_{B_1}(-u)^{n+k+1}~dx}=\lambda_k(B_1).
    \end{equation}
    Set
    \[
    h_m=-\psi_m, \text{ and }H_m(s)=\inf_{0\le r<1}\frac{1-rs}{h_m(r)} \text{ for }s\in[0,1].
    \]
    Apply Proposition \ref{gauge-radial transfer} to $z_m$, and we can find a sequence of admissible functions $w_{m,j}\subset \mathcal{C}_0(\Omega)$, such that
    \[
    \lim_{j\to\infty}Q_k^\Omega(w_{m,j})=\frac{\int_{U^\circ}(1+a\cdot \eta)^kH_m(\rho_{U^\circ}(\eta))^{-n-k-1}~d\eta}{n|U|\int_0^1h_m(r)^{n+k+1}r^{n-1}~dr}=:L_m.
    \]
    It follows that 
    \begin{equation}\label{lambdakomega le lm}
        \lambda_k(\Omega)\le L_m.
    \end{equation}
    Set $q_m(s)=H_m(s)^{-n-k-1}$ for $s\in[0,1]$. By \eqref{polar} we can verify that
    \begin{gather}
    \int_{U^\circ}q_m(\rho_{U^\circ}(\eta))~d\eta=n|U^\circ|\int_0^1q_m(r)r^{n-1}~dr,\label{int1} \\
    \int_{U^\circ}\eta\cdot q_m(\rho_{U^\circ}(\eta))~d\eta=0. \label{int2}
    \end{gather}
    Define a probability measure
    \[
    d\nu_m=\frac{q_m(\rho_{U^\circ}(\eta))~d\eta}{\int_{U^\circ}q_m(\rho_{U^\circ}(\eta))~d\eta}.
    \]
    Since the map $t\mapsto t^k$ is strictly concave, by Jensen's inequality (see, \cite[Theorem 1.7.3]{Niculescu-Persson}) and \eqref{int2}, we deduce 
    \[
    \int_{U^\circ}(1+a\cdot\eta)^k~d\nu_m\le \left(1+a\cdot \int_{U^\circ}\eta~d\nu_m \right)^k=1.
    \]
    Multiplying both sides of the inequality above by $\int_{U^\circ} q_m(\rho_{U^\circ}(\eta))~d\eta$, and by \eqref{int1} we obtain
    \begin{align*}
    \int_{U^\circ}(1+a\cdot\eta)^kq_m(\rho_{U^\circ}(\eta))~d\eta&\le \int_{U^\circ}q_m(\rho_{U^\circ}(\eta))~d\eta\\
    &=n|U^\circ|\int_0^1q_m(r)r^{n-1}~dr.
    \end{align*}
    Hence, 
    \[
    L_m\le \frac{|U^\circ|}{|U|}\frac{\int_0^1q_m(r)r^{n-1}~dr}{\int_0^1h_m(r)^{n+k+1}r^{n-1}~dr}.
    \]
    In addition, since $z_m$ is radial, by Proposition \ref{polar transformation} we have
    \begin{align*}
    Q_k^{B_1}(z_m)&=\frac{\int_{B_1} \left(\inf_{x\in B_1}\frac{1-x\cdot y}{-z_m(x)}\right)^{-n-k-1}~dy}{\int_{B_1}(-z_m)^{n+k+1}~dx}\\
    &=\frac{\int_0^1\left(\int_{\partial B_r} H_m(r)^{-n-k-1}~d\sigma\right)~dr}{\int_0^1\left(\int_{\partial B_r} h_m(r)^{n+k+1}~d\sigma\right)~dr}\\
    &=\frac{\int_0^1 q_m(r)r^{n-1}~dr}{\int_0^1h_m(r)^{n+k+1}r^{n-1}~dr}.
    \end{align*}
    Therefore, we deduce
    \begin{equation}\label{Lm less than quotient times QkB1}
        L_m\le \frac{|U^\circ|}{|U|}Q_k^{B_1}(z_m).
    \end{equation}
    By \eqref{lambdakomega le lm} and \eqref{Lm less than quotient times QkB1}, letting $m\to\infty$ gives
    \[
    \lambda_k(\Omega)\le \frac{|U^\circ|}{|U|}\lambda_k(B_1).
    \]
    Since $|U|=|\Omega|$, by Blaschke–Santaló inequality we have
    \begin{equation}\label{preresult}
    F_k(\Omega)\le |U^\circ||U|\lambda_k(B_1)\le \omega_n^2\lambda_k(B_1).
    \end{equation}
    Consider the linear transformation $A=(|\Omega|/\omega_n)^{1/n}I_n$ and apply Proposition \ref{Affine invariance}, and one can verify that $|B_\Omega|^2\lambda_k(B_\Omega)=|B_1|^2\lambda_k(B_1)$. Since $|B_\Omega|=|\Omega|$, by \eqref{preresult} we finally obtain
    \[
    \lambda_k(\Omega)\le \lambda_k(B_\Omega).
    \]

    In what follows, we verify the equality condition. If $\Omega$ is an ellipsoid centered at $0$, then by affine invariance we immediately have $\lambda_k(\Omega)=\lambda_k(B_\Omega)$.

    Conversely, suppose $\lambda_k(\Omega)=\lambda_k(B_\Omega)$. The second inequality in \eqref{preresult} and the equality condition in Blaschke–Santaló inequality ensures that $\Omega$ is an ellipsoid, which can be written as
    \[
    \Omega=c+A(B_R)
    \]
    where $A$ is an invertible linear transformation. Suppose $c\ne 0$. Set $b=A^{-1}c\ne 0$. By Proposition \ref{Affine invariance}, we have 
    \begin{equation}\label{Fk}
    F_k(\Omega)=F_k(B_R+b)=F_k(B_1+\beta)
    \end{equation}
    where $\beta=b/R$ satisfying $0<|\beta|<1$. Define $D=B_1+\beta$, and then $D-\beta=(D-\beta)^\circ=B_1$. Set
    \[
    h(r)=-\phi(r),\quad H(s)=\inf_{0\le r<1}\frac{1-rs}{h(r)},\quad q_\infty(s)=H(s)^{-n-k-1}.
    \]
    Observe that the Minkowski gauge on $B_1$ is $\rho_{B_1}(\eta)=|\eta|$. Define probability measures
    \[
    d\nu_m=\frac{q_m(|\eta|)~d\eta}{\int_{B_1}q_m(|\eta|)~d\eta},\quad d\nu_\infty=\frac{q_\infty(|\eta|)~d\eta}{\int_{B_1}q_\infty(|\eta|)~d\eta}.
    \]
    One can verify that $h$ is a strictly decreasing and strictly concave function on $[0,1]$ satisfying
    \[
    h>0\text{ on }[0,1),\quad h(1)=0,\quad h'(1)<0.
    \]
    Similarly, $h_m$ also has the same properties. Since $z_m\to u$ in $C^2(\overline{B}_1)$, it follows that $h_m\to h$ in $C^2[0,1]$. Clearly $H$ is continuous on $[0,1]$. For any $s\in(0,1)$, we have $\frac{1-rs}{h(r)}\to \infty$ as $r\to 1-$, so the minimum of $r\mapsto \frac{1-rs}{h(r)}$ is attained in $[0,r_s]$ for some $0<r_s<1$. Thus $H$ converges pointwise in $[0,1)$. Moreover, at the right endpoint,
    \[
    H_m(1)=\inf_{0\le r<1}\frac{1-r}{h_m(r)}=\lim_{r\to 1-}\frac{1-r}{\psi_m(1)-\psi_m(r)}=\frac1{\psi_m'(1)}\to \frac1{\phi'(1)}=H(1)\quad \text{as }m\to\infty.
    \]
    For each $m$, clearly $H_m$ is nonincreasing. Therefore, we can easily deduce $H_m\to H$ in $C[0,1]$. Note that the image range of $H_m$ is $[\phi_m'(1)^{-1},h_m(0)^{-1}]$, $\phi_m'(1)^{-1}>c>0$ for sufficiently large $m$, and the map $t\mapsto t^{-n-k-1}$ is Lipschitz on the image range of $H_m$. This implies that $q_m\to q_\infty$ in $C[0,1]$. It follows that
    \[
    \frac{q_m(|\eta|)}{\int_{B_1} q_m(|\eta|)~d\eta}\to\frac{q_\infty(|\eta|)}{\int_{B_1} q_\infty(|\eta|)~d\eta}\quad \text{in }C(\overline{B}_1),
    \]
    which implies that $\nu_m$ converges weakly to $\nu_\infty$. Define
    \[
    A_m=\int_{B_1}(1+\beta\cdot\eta)^k~d\nu_m,\quad A_\infty=\int_{B_1}(1+\beta\cdot\eta)^k~d\nu_\infty.
    \]
    Then we have $A_m\to A_\infty$. By \eqref{QkB1 tends to lambdakB1},  \eqref{lambdakomega le lm} and \eqref{int1} we obtain
    \begin{align}\label{lambdakD le lambdakB1Ainfty}
        \lambda_k(D)&\le L_m\nonumber\\
        &=\frac{\int_{B_1}(1+\beta\cdot\eta)^k q_m(|\eta|)~d\eta}{n\omega_n\int_0^1h_m(r)^{n+k+1}r^{n-1}~dr}\nonumber\\
        &=\frac{\int_{B_1}q_m(|\eta|)~d\eta \cdot\int_{B_1}(1+\beta\cdot\eta)^k~d\nu_m}{n\omega_n\int_0^1h_m(r)^{n+k+1}r^{n-1}~dr}\nonumber\\
        &=\frac{n\omega_n\int_0^1q_m(r)r^{n-1}~dr\cdot \int_{B_1}(1+\beta\cdot\eta)^k~d\nu_m}{n\omega_n\int_0^1h_m(r)^{n+k+1}r^{n-1}~dr}\nonumber\\
        &=Q_k^{B_1}(z_m) A_m\nonumber \\
        &\to \lambda_k(B_1)A_\infty\quad\text{as }m\to\infty.
    \end{align}
    By Jensen's inequality,
    \[
    A_\infty\le\left(1+\int_{B_1}\beta\cdot\eta~d\nu_\infty\right)^k=1.
    \]
    If $A_\infty=1$, then the equality condition of Jensen's inequality (see, \cite[Theorem 1.7.3]{Niculescu-Persson}) implies that $1+\beta\cdot\eta=\mathrm{const}$ in $B_1$, which is impossible. Thus, we have $A_\infty<1$. Therefore, \eqref{lambdakD le lambdakB1Ainfty} yields $\lambda_k(D)<\lambda_k(B_1)$. By Proposition \ref{Affine invariance} and \eqref{Fk} we have
    \[
    F_k(\Omega)=F_k(D)<F_k(B_1)=F_k(B_\Omega),
    \]
    which contradicts the assumption $\lambda_k(\Omega)=\lambda_k(B_\Omega)$.
\end{proof}

In what follows we will treat the linear case $k=1$. We first prove a lemma.
\begin{lem}\label{translation}
    If $R>0$ and $b\in\mathbb{R}^n$ satisfy $0<|b|<R$, then
    \[
    \lambda_1(B_R+b)<\lambda_1(B_R).
    \]
\end{lem}
\begin{proof}
    Let $u=\phi(\lvert\cdot\rvert)$ be the radial eigenfunction on $B_R$. We have $\lambda_1(B_R)=Q_1^{B_R}(u)$. By Lemma \ref{approximate}, we can find $\{w_j\}\subset C^\infty(\overline{B}_R)$ satisfying $w_j|_{\partial B_R}=0$, $D^2w_j>0$ on $\overline{B}_R$, and $w_j\to u$ in $C^2(\overline{B}_R)$. Write $\Omega_b=B_R+b$, and define
    \[
    v_j(y)=w_j(y-b),\quad v(y)=u(y-b)\quad\text{for }y\in\Omega_b.
    \]
    Direct computation yields
    \begin{equation}\label{energy after translation}
    \int_{\Omega_b}(-v_j)v_j^\star \det D^2v_j~dy=\int_{B_R} (-w_j)w_j^\star\det D^2w_j~dx+\int_{B_R}(-w_j)(b\cdot Dw_j)\det D^2w_j~dx.
    \end{equation}
    Since $w_j=\psi_j(\lvert\cdot\rvert)$ is radial, the gradient of $w_j$ is
    \[
    Dw_j(x)=\psi_j'(|x|)\frac x{|x|},
    \]
    which implies that the integrand of the second term on the right-hand side of \eqref{energy after translation} is odd. Hence
    \[
    \int_{\Omega_b}(-v_j)v_j^\star \det D^2v_j~dy=\int_{B_R} (-w_j)w_j^\star\det D^2w_j~dx.
    \]
    Moreover, we have
    \[
    \int_{\Omega_b}(-v_j)^{n+2}~dy=\int_{B_R}(-w_j)^{n+2}~dx.
    \]
    It follows that $Q_1^{B_R}(w_j)=Q_1^{\Omega_b}(v_j)$. By $C^2$ convergence we obtain
    \[
    \lambda_1(B_R)=\lim_{j\to\infty}Q_1^{\Omega_b}(v_j).
    \]
    Define the residual
    \[
    \mathcal{R}(y)=v^\star(y)\det D^2v(y)-\lambda_1(B_R)(-v(y))^{n+1},\quad y\in \Omega_b.
    \]
    For $x=y-b$, we have
    \[
    \mathcal{R}(y)=(b\cdot Du(x))\det D^2u(x).
    \]
    Along the segment $x=r\frac{b}{|b|},\ 0<r<R$, the residual is
    \[
    \mathcal{R}(y)=|b|\phi'(r)\det D^2u(x)>0.
    \]
    Select a nonnegative cut-off function $\chi\in C_c^\infty(\Omega_b)$ whose nonempty support is contained in $\{y\in\Omega_b:~\mathcal{R}(y)>0\}$. Define a perturbation $\eta=\chi \mathcal{R}$. Then $\eta$ is nonnegative, and $\operatorname{supp}\eta$ is contained in $\Omega_b$. For $s\ge 0$, define
    \[
    \zeta_{j,s}(y)=v_j(y)+s\eta(y),\quad y\in\Omega_b.
    \]
    Since $v_j\to v$ in $C^2(\overline{\Omega}_b)$, there exists $s_0>0$ and $j_0\in\mathbb{N}$ such that $\zeta_{j,s}|_{\partial\Omega_b}=0$ and $D^2\zeta_{j,s}>0$ in $\Omega_b$ whenever $0\le s\le s_0,\ j\ge j_0$. This implies that $\zeta_{j,s}$ is an admissible function. The first-variation formula (see \cite[(2.2)-(2.8)]{Tong-Yau}) yields
    \[
    \frac{d}{ds}\left[\int_{\Omega_b}(-\zeta_{j,s})\zeta_{j,s}^\star\det D^2\zeta_{j,s}~dy\right]=-(n+2)\int_{\Omega_b}\eta \zeta_{j,s}^\star\det D^2\zeta_{j,s}~dy.
    \]
    Then
    \[
    \frac{d}{ds}Q_1^{\Omega_b}(\zeta_{j,s})=-\frac{n+2}{\int_{\Omega_b}(-\zeta_{j,s})^{n+2}~dy}\int_{\Omega_b}\eta\left[\zeta_{j,s}^\star\det D^2\zeta_{j,s}-Q_1^{\Omega_b}(\zeta_{j,s})(-\zeta_{j,s})^{n+1}\right]~dy.
    \]
    Since $\zeta_{j,s}\to\zeta_{s}=v+s\eta$ in $C^2(\overline{\Omega}_b)$ uniformly with respect to $s\in[0,s_0]$ as $j\to\infty$, we deduce
    \[
    \lim_{j\to\infty}\frac{d}{ds}Q_1^{\Omega_b}(\zeta_{j,s})=G(s)\quad \text{uniformly with respect to }s\in[0,s_0],
    \]
    where
    \[
    G(s)=-\frac{n+2}{\int_{\Omega_b}(-\zeta_{s})^{n+2}~dy}\int_{\Omega_b}\eta\left[\zeta_{s}^\star\det D^2\zeta_{s}-Q_1^{\Omega_b}(\zeta_{s})(-\zeta_{s})^{n+1}\right]~dy.
    \]
    We compute
    \[
    G(0)=-\frac{n+2}{\int_{\Omega_b}(-v)^{n+2}~dy}\int_{\Omega_b}\eta\mathcal{R}~dy<0.
    \]
    The continuity of $G$ ensures there exists $\tau\in(0,s_0]$ and $N\in\mathbb{N}$ such that
    \begin{gather}
        G(s)\le\frac 34G(0),\quad s\in[0,\tau],\nonumber \\
        \frac d{ds}Q_1^{\Omega_b}(\zeta_{j,s})\le \frac{G(0)}2,\quad j\ge N,~s\in[0,\tau].  \label{cmx}
    \end{gather}
    Integrate \eqref{cmx} from $0$ to $\tau$:
    \[
    Q_1^{\Omega_b}(v_j+\tau\eta)\le Q_1^{\Omega_b}(v_j)+\frac{\tau}2G(0).
    \]
    For sufficiently large $j$, we have
    \[
    Q_1^{\Omega_b}(v_j)<\lambda_1(B_R)-\frac{\tau}4G(0).
    \]
    Therefore, we deduce
    \[
    \lambda_1(\Omega_b)\le Q_1^{\Omega_b}(v_j+\tau\eta)<\lambda_1(B_R)+\frac{\tau}4G(0)<\lambda_1(B_R).
    \]
\end{proof}

We proceed to prove the isoperimetric inequality for the case $k=1$.
\begin{theorem}[Isoperimetric inequality for $k=1$]
    If $\Omega\in\mathcal{E}$, then
    \[
    \lambda_1(\Omega)\le \lambda_1(B_\Omega),
    \]
    where equality holds if and only if $\Omega$ is an ellipsoid centered at the origin.
\end{theorem}
\begin{proof}
    Let $a$ be the Santaló point of $\overline{\Omega}$, and $U=\Omega-a$. By Lemma \ref{radial}, let $u=\phi(\lvert\cdot\rvert)$ be the eigenfunction on $B_1$. By Lemma \ref{approximate}, we can find a sequence of functions $z_m=\psi_m(\lvert\cdot\rvert)\in C^\infty(\overline{B}_1)$ with $z_m|_{\partial B_1}=0$ and $D^2z_m>0$ on $\overline{B}_1$, such that $z_m\to u$ in $C^2(\overline{B}_1)$. Set
    \[
    h_m(r)=-\psi_m(r),\quad H_m(s)=\inf_{0\le r<1}\frac{1-rs}{h_m(r)}.
    \]
    As in the proof of Theorem \ref{sublinear}, we have
    \begin{gather}
    \lim_{m\to\infty}Q_1^{B_1}(z_m)=\lambda_1(B_1),\nonumber\\
    \lambda_1(\Omega)\le \frac{\int_{U^\circ}(1+a\cdot\eta)H_m(\rho_{U^\circ}(\eta))^{-n-2}~d\eta}{n|U|\int_0^1h_m(r)^{n+2}r^{n-1}~dr},\label{1}\\
    \int_{U^\circ}\eta H_m(\rho_{U^\circ}(\eta))^{-n-2}~d\eta=0.\label{2}
    \end{gather}
    Substitute \eqref{2} into \eqref{1} yields
    \begin{align*}
    \lambda_1(\Omega)&\le\frac{\int_{U^\circ}H_m(\rho_{U^\circ}(\eta))^{-n-2}~d\eta}{n|U|\int_0^1h_m(r)^{n+2}r^{n-1}~dr}\\
    &=\frac{n|U^\circ|\int_0^1H_m(s)^{-n-2}s^{n-1}~ds}{n|U|\int_0^1h_m(r)^{n+2}r^{n-1}~dr}\\
    &=\frac{|U^\circ|}{|U|}Q_1^{B_1}(z_m)\\
    &\to\frac{|U^\circ|}{|U|}\lambda_1(B_1)\quad \text{as }m\to\infty.
    \end{align*}
    Finally the same argument in the proof of Theorem \ref{sublinear} shows that
    \[
    \lambda_1(\Omega)\le\lambda_1(B_\Omega).
    \]
    
    In what follows, we verify the equality condition. If $\Omega$ is an ellipsoid centered at $0$, then by affine invariance the equality must hold. Conversely, suppose $\lambda_1(\Omega)=\lambda_1(B_\Omega)$. We have used Blaschke–Santaló inequality in our previous proof, so $\Omega$ is an ellipsoid. Then the affine invariance and Lemma \ref{translation} imply that $\Omega$ is centered at $0$.
\end{proof}

\section{The case $k>1$}\label{superlinearsection}
To prove the isoperimetric inequality for the superlinear case $k>1$, we first prove three technical lemmas.
\begin{lem}\label{lm1}
    Suppose $k>1$ and $\Omega\in\mathcal{E}$. Let $q:[0,1]\to(0,\infty)$ be a continuous function. Define 
    \begin{gather*}
    J_q(\Omega,a)=\int_{L_a}(1+a\cdot\eta)^kq(\rho_{L_a}(\eta))~d\eta,\quad a\in \Omega,\\
    M_q(\Omega)=\inf_{a\in \Omega}J_q(\Omega,a),
    \end{gather*}
    where $L_a=(\Omega-a)^\circ$. Then $a\mapsto J_q(\Omega,a)$ is strictly convex in $\Omega$, tends to $+\infty$ as $a\to\partial \Omega$, and has a unique minimizer in $\Omega$.
\end{lem}
\begin{proof}
    Consider the coordinate transformation 
    \[
    T:[0,1]\times\mathbb{S}^{n-1}\to L_a,~ \eta=\frac{r\theta}{h_{\Omega}(\theta)-a\cdot \theta}.
    \]
    Then $J_q(\Omega,a)$ can be written as the polar integral
    \[
    J_q(\Omega,a)=\int_{\mathbb{S}^{n-1}}\int_0^1q(r)r^{n-1}h_\Omega(\theta)^{-n}\varphi_r\left(\frac{a\cdot\theta}{h_\Omega(\theta)}\right)~drd\theta,
    \]
    where $\varphi_r(t)=(1-(1-r)t)^k(1-t)^{-n-k}$ for $t<1$. One can verify by direct computation that $\varphi_r''>0$ on $(0,1)$. For any $v\in\mathbb{R}^n\setminus\{0\}$, we have
    \[
    \left.\frac{\partial^2}{\partial t^2}\varphi_r\left(\frac{(a+tv)\cdot \theta}{h_\Omega(\theta)}\right)\right\rvert_{t=0}=\varphi''_r\left(\frac{a\cdot\theta}{h_\Omega(\theta)}\right)\left(\frac{v\cdot\theta}{h_\Omega(\theta)}\right)^2\ge 0.
    \]
    Hence,
    \[
    \left.\frac{\partial^2}{\partial t^2}J_q(\Omega,a+tv)\right\vert_{t=0}=\int_{\mathbb{S}^{n-1}}\int_0^1q(r)r^{n-1}h_\Omega(\theta)^{-n-2}(v\cdot\theta)^2\varphi_r''\left(\frac{a\cdot\theta}{h_\Omega(\theta)}\right)~drd\theta>0,
    \]
    which implies that $a\mapsto J_q(\Omega,a)$ is strictly convex. Since $q$ has a positive lower bound, the same argument as in the proof of Proposition \ref{Weighted Blaschke–Santaló type inequality} yields
    \[
    \lim_{a\to\partial \Omega}J_q(\Omega,a)=+\infty.
    \]
    It follows that $J_q(\Omega,\cdot)$ has a unique minimizer in $\Omega$.
\end{proof}

\begin{lem}\label{lm2}
    Let $k>1$ and $\Omega\in\mathcal{E}$. Suppose $w_B=\psi(\lvert\cdot\rvert)\in C^\infty(\overline{B}_1)$ satisfies $w_B|_{\partial B_1}=0$, and $D^2w_B>0$ in $\overline{B}_1$. Set
    \begin{gather*}
        h(r)=-\psi(r),\quad I_h=\int_0^1h(r)^{n+k+1}r^{n-1}~dr,\quad H(s)=\inf_{0\le r<1}\frac{1-rs}{h(r)},\\
        q(s)=H(s)^{-n-k-1},\quad \mu_q=\int_0^1q(s)s^{n-1}~ds.
    \end{gather*}
    For $a\in\Omega$, define $J_q(\Omega,a)$ and $M_q(\Omega)$ as in Lemma \ref{lm1}. Then $Q_k^{B_1}(w_B)=\mu_q/I_h$, and
    \[
    F_k(\Omega)\le \frac{|\Omega|M_q(\Omega)}{n\mu_q}Q_k^{B_1}(w_B).
    \]
\end{lem}
\begin{proof}
    By Proposition \ref{gauge-radial transfer}, we can find $\{v_j\}\subset \mathcal{C}_0(\Omega)$ such that
    \[
    \lim_{j\to\infty}Q_k^\Omega(v_j)=\frac{\int_{(\Omega-a)^\circ}(1+a\cdot\eta)^k H(\rho_{(\Omega-a)^\circ}(\eta))^{-n-k-1}~d\eta}{n|\Omega|\int_0^1 h(r)^{n+k+1}r^{n-1}~dr}=\frac{J_q(\Omega,a)}{n|\Omega|I_h},
    \]
    which implies that
    \[
    \lambda_k(\Omega)\le\frac{J_q(\Omega,a)}{n|\Omega|I_h}\quad \text{for all }a\in \Omega.
    \]
    By definition of $M_q(\Omega)$, we obtain
    \[
    \lambda_k(\Omega)\le\frac{M_q(\Omega)}{n|\Omega|I_h},
    \]
    which is equivalent to say
    \begin{equation}\label{middle1}
    F_k(\Omega)\le \frac{|\Omega|M_q(\Omega)}{nI_h}.
    \end{equation}
    By Proposition \ref{polar transformation}, we have
    \begin{equation}\label{middle2}
    Q_k^{B_1}(w_B)=\frac{\int_{B_1}((-w)^\circ)^{-n-k-1}~dy}{\int_{B_1}(-w)^{n+k+1}~dx}=\frac{\int_0^1H(s)^{-n-k-1}s^{n-1}~ds}{\int_0^1 h(r)^{n+k+1}r^{n-1}~dr}=\frac{\mu_q}{I_h}.
    \end{equation}
    Finally, \eqref{middle1} and \eqref{middle2} finishes our proof.
\end{proof}

\begin{lem}\label{lm3}
    Suppose $k>1$, $\Omega\in\mathcal{E}$, and $q:[0,1]\to(0,\infty)$ is a nondecreasing continuous function. Define $J_q(\Omega,a)$, $M_q(\Omega)$, $\mu_q$ as in Lemma \ref{lm2}. Then
    \begin{equation}\label{step}
    |\Omega|M_q(\Omega)\le n\omega_n^2\mu_q,
    \end{equation}
    and equality holds if $\Omega$ is an ellipsoid centered at $0$.
    
    Moreover, if we assume $q$ is strictly increasing, then equality holds if and only if $\Omega$ is an ellipsoid centered at $0$.
\end{lem}
\begin{proof}
    For $a\in\Omega$ and $\alpha\ge 0$, define
    \[
    \Phi_\alpha(\Omega,a)=\int_{L_a}(1+a\cdot \eta)^\alpha~d\eta,
    \]
    where $L_a=(\Omega-a)^\circ$. By \eqref{new form}, we have
    \[
    \Phi_\alpha(\Omega,a)=\int_{\Omega^\circ}(1-a\cdot z)^{-n-k}~dz.
    \]
    As in the proof of Proposition \ref{Weighted Blaschke–Santaló type inequality}, $\Phi_{k-1}(\Omega,\cdot)$ is strictly convex in $\Omega$, tends to $+\infty$ on $\partial\Omega$, and has a unique minimizer $a_*\in\Omega$. The gradient of $\Phi_{k-1}(\Omega,\cdot)$ at $a_*$, and after using the transformation $\eta=\frac{z}{1-a_*\cdot z}$ it turns out to be
    \begin{equation}\label{c}
    \int_{L_{a_*}}\eta(1+a_*\cdot\eta)^{k-1}~d\eta=0.
    \end{equation}
    Taking the inner product with $a_*$ yields
    \begin{equation}
    \Phi_k(\Omega,a_*)=\Phi_{k-1}(\Omega,a_*).
    \end{equation}
    Define 
    \[
    g(r)=\int_{L_{a_*}}(1+ra_*\cdot\eta)^k~d\eta\quad\text{for }0\le r\le 1.
    \]
    Note that $1+ra_*\cdot\eta=1-r+r(1+a_*\cdot\eta)>0$. We compute that
    \begin{equation}\label{g''}
    g''(r)=k(k-1)\int_{L_{a_*}}(a_*\cdot\eta)^2(1+ra_*\cdot\eta)^{k-2}~d\eta\ge0,
    \end{equation}
    so $g$ is convex on $[0,1]$. Since
    \[
    g'(1)=k\int_{L_{a_*}}(a_*\cdot\eta)(1+a_*\cdot\eta)^{k-1}~d\eta=0,
    \]
    we deduce that $g(r)\ge g(1)$ for all $0\le r\le 1$. We observe $g(1)=\Phi_k(\Omega,a_*)$, so
    \[
    g(r)\ge \Phi_{k-1}(\Omega,a_*)\quad\text{for all }0\le r\le 1.
    \]
    We further define
    \[
    F(r)=\int_{rL_{a_*}}(1+a_*\cdot\eta)^k~d\eta.
    \]
    Then
    \begin{equation}\label{Fr}
    F(r)=r^ng(r)\ge r^n\Phi_{k-1}(\Omega,a_*)\quad \text{for all }0\le r\le 1.
    \end{equation}

    Now we introduce a Lebesgue-Stieltjes measure $\nu_q$ with respect to the given function $q$ by
    \[
    \nu_q((s,t])=q(t)-q(s)\quad\text{for }0\le s<t\le 1.
    \]
    It follows that 
    \[
    q(s)=q(1)-\int_{(s,1]}d\nu_q(r)\quad \text{for }0\le s\le 1.
    \]
    We use integration by parts in the following computation:
    \begin{align}\label{long}
        J_q(\Omega,a_*)&=\int_{L_{a_*}}(1+a_*\cdot\eta)^kq(\rho_{L_{a_*}}(\eta))~d\eta \nonumber \\
        &=\int_{L_{a_*}}(1+a_*\cdot\eta)^k\left[q(1)-\int_{(\rho_{L_{a_*}}(\eta),1]}d\nu_q(r)\right]~d\eta \nonumber \\
        &=q(1)\Phi_k(\Omega,a_*)-\int_{L_{a_*}}(1+a_*\cdot\eta)^k\left[\int_{(0,1]}\chi_{\{\rho_{L_{a_*}}(\eta)<r\}}~d\nu_q(r)\right]~d\eta \nonumber \\
        &=q(1)\Phi_k(\Omega,a_*)-\int_{(0,1]}\int_{\{\eta\in L_{a_*}:~\rho_{L_{a_*}}(\eta)<r\}}(1+a_*\cdot\eta)^k~d\eta d\nu_q(r)\nonumber \\
        &=q(1)\Phi_k(\Omega,a_*)-\int_{(0,1]}\int_{rL_{a_*}}(1+a_*\cdot\eta)^k~d\eta d\nu_q(r) \nonumber \\
        &=q(1)\Phi_k(\Omega,a_*)-\int_{(0,1]}F(r)~d\nu_q(r) \nonumber \\
        &\le q(1)\Phi_k(\Omega,a_*)-\Phi_{k-1}(\Omega,a_*)\int_{(0,1]}r^n~d\nu_q(r) \\
        &=\Phi_{k-1}(\Omega,a_*)\left[ q(1)-\int_{(0,1]} r^n~d\nu_q(r)\right] \nonumber \\
        &=n\Phi_{k-1}(\Omega,a_*)\int_0^1q(r)r^{n-1}~dr \nonumber \\
        &=n\mu_q\Phi_{k-1}(\Omega,a_*). \nonumber
    \end{align}
    It follows that
    \[
    M_q(\Omega)\le n\mu_q\Phi_{k-1}(\Omega,a_*).
    \]
    Multiplying both sides by $|\Omega|$ and applying Proposition \ref{Weighted Blaschke–Santaló type inequality}, we obtain
    \begin{equation}\label{Omega MqOmega}
    |\Omega|M_q(\Omega)\le n\mu_q|\Omega|\Phi_{k-1}(\Omega,a_*)\le n\mu_q\omega_n^2.
    \end{equation}

    If we assume $\Omega=A(B_1)$ is an ellipsoid centered at the origin for some invertible linear transformation $A$, then we have
    \begin{align*}
        |\Omega|M_q(\Omega)&=|\Omega|J_q(\Omega,0)=|\Omega|\int_{\Omega^\circ}q(\rho_{\Omega^\circ}(\eta))~d\eta\\
        &=n|\Omega||\Omega^\circ|\int_0^1 q(r)r^{n-1}~dr=n\mu_q\omega_n^2.
    \end{align*}

    Now we further assume that $q$ is strictly increasing, and the equality in \eqref{step} holds. By \eqref{long}, we have
    \begin{equation}\label{equality hold}
    J_q(\Omega,a_*)=n\mu_q\Phi_{k-1}(\Omega,a_*).
    \end{equation}
    Suppose for contradiction that $a_*\ne 0$. By \eqref{g''}, we deduce that $g$ is strictly convex on $[0,1]$. Thus, $g(r)>g(1)$ for all $0\le r<1$. By \eqref{Fr}, the inequality in \eqref{long} must be strict since $q$ is strictly increasing, which contradicts our assumption. Hence, we obtain $a_*=0$. By \eqref{c}, 
    \[
    \int_{\Omega^\circ}\eta~d\eta=0,
    \]
    which implies that $0$ is the Santaló point of $\Omega$. Moreover, we have used Blaschke–Santaló inequality in \eqref{Omega MqOmega}, the equality condition ensures that $\Omega$ is an ellipsoid.
\end{proof}

Now we can prove the isoperimetric inequality.
\begin{theorem}[Isoperimetric inequality for $k>1$]\label{superlinear}
    If $k>1$ and $\Omega\in\mathcal{E}$, then
    \begin{equation}\label{superresult}
    \lambda_k(\Omega)\le\lambda_k(B_\Omega),
    \end{equation}
    where equality holds if and only if $\Omega$ is an ellipsoid centered at the origin.
\end{theorem}
\begin{proof}
    By Lemma \ref{radial}, let $u=\phi(\lvert\cdot\rvert)$ be the eigenfunction on $B_1$. By Lemma \ref{approximate}, we can find a sequence of functions $z_m=\psi_m(\lvert\cdot\rvert)\in C^\infty(\overline{B}_1)$ with $z_m|_{\partial B_1}=0$ and $D^2z_m>0$ on $\overline{B}_1$, such that $z_m\to u$ in $C^2(\overline{B}_1)$. Set
    \begin{gather*}
    h_m=-\psi_m,\quad h=-\phi,\quad H_m(s)=\inf_{0\le r<1} \frac{1-rs}{h_m(r)},\quad H(s)=\inf_{0\le r<1}\frac{1-rs}{h(r)},\\
    q_m(s)=H_m(s)^{-n-k-1},\quad q_\infty(s)=H(s)^{-n-k-1}.
    \end{gather*}
    As in the proof of Theorem \ref{sublinear}, we can show that $q_m\to q_\infty$ in $C[0,1]$. One can verify $H$ is strictly decreasing, which implies that $q_\infty$ is strictly increasing. For arbitrary $a\in\Omega$ and continuous nondecreasing function $q:[0,1]\to(0,\infty)$, define
    \[
    J_q(\Omega,a)=\int_{L_a}(1+a\cdot\eta)^kq(\rho_{L_a(\eta)})~d\eta,\quad M_q(\Omega)=\inf_{a\in\Omega}J_q(\Omega,a),\quad \mu_q=\int_0^1q(r)r^{n-1}~dr,
    \]
    where $L_a=(\Omega-a)^\circ$. By uniformly convergence it is obvious that
    \begin{equation}\label{lim of mu}
        \lim_{m\to\infty}\mu_{q_m}=\mu_{q_\infty}.
    \end{equation}
    We claim 
    \begin{equation}\label{lim of Mq}
        \lim_{m\to\infty}M_{q_m}(\Omega)=M_{q_\infty}(\Omega).
    \end{equation}
    To prove \eqref{lim of Mq}, let $a_m$ be the minimizer of $J_{q_m}(\Omega,\cdot)$. Since $q_m$ converges uniformly to $q_\infty$ and $q_\infty$ is positive, there exists $0<c<C$, such that $c\le q_m\le C$ for sufficiently large $m$. It follows that
    \begin{equation}\label{estimate of J}
    cJ_1(\Omega,a_m)\le J_{q_m}(\Omega,a_m)\le J_{q_m}(\Omega,0)\le CJ_1(\Omega,0),
    \end{equation}
    where $J_1(\Omega,a)=\int_{L_a}(1+a\cdot \eta)^k~d\eta$. Lemma \ref{lm1} shows that $J_1(\Omega,\cdot)$ diverges on $\partial\Omega$, so by \eqref{estimate of J} we can find a compact subset $K\subset\Omega$ such that $a_m\in K$ for sufficiently large $m$. For any $a\in K$, we have
    \begin{align*}
        |J_{q_m}(\Omega,a)-J_{q_\infty}(\Omega,a)|&\le \int_{L_a}(1+a\cdot\eta)^k|q_m(\rho_{L_a}(\eta))-q_\infty(\rho_{L_a}(\eta))|~d\eta\\
        &\le \left \| q_m-q_\infty  \right \|_{C^0[0,1]}J_1(\Omega,a)\\
        &\le C_K \left \| q_m-q_\infty  \right \|_{C^0[0,1]},
    \end{align*}
    which implies that $J_{q_m}(\Omega,\cdot)$ converges uniformly to $J_{q_\infty}(\Omega,\cdot)$ in $K$. Let $a_\infty$ be the minimizer of $J_{q_\infty}(\Omega,\cdot)$. Without loss of generality, assume $a_\infty\in K$. Set
    \[
    \delta_m=\sup_{a\in K}|J_{q_m}(\Omega,a)-J_{q_\infty}(\Omega,a)|\to 0.
    \]
    Then we obtain
    \[
    M_{q_m}(\Omega)=J_{q_m}(\Omega,a_m)\le J_{q_m}(\Omega,a_\infty)\le J_{q_\infty}(\Omega,a_\infty)+\delta_m=M_{q_\infty}(\Omega)+\delta_m.
    \]
    Similarly $M_{q_\infty}(\Omega)\le M_{q_m}(\Omega)+\delta_m$. Hence,
    \[
    |M_{q_m}(\Omega)-M_{q_\infty}(\Omega)|\le\delta_m,
    \]
    which implies \eqref{lim of Mq}.

    Now by \eqref{lim of mu} and \eqref{lim of Mq}, we deduce
    \begin{equation}\label{lim of Cj}
        \lim_{m\to\infty}\frac{|\Omega|M_{q_m}(\Omega)}{n\mu_{q_m}}=\frac{|\Omega|M_{q_\infty}(\Omega)}{n\mu_{q_\infty}}.
    \end{equation}
    By Lemma \ref{lm3}, we have
    \begin{equation}\label{ineq1}
    \frac{|\Omega|M_{q_\infty}(\Omega)}{n\mu_{q_\infty}}\le \omega_n^2,
    \end{equation}
    where equality holds if and only if $\Omega$ is an ellipsoid centered at $0$. By Lemma \ref{lm2}, we have
    \begin{equation}\label{ineq2}
    F_k(\Omega)\le\frac{|\Omega|M_{q_m}(\Omega)}{n\mu_{q_m}}Q_k^{B_1}(z_m).
    \end{equation}
    As in the proof of Theorem \ref{sublinear}, we have
    \begin{equation}\label{ineq3}
        \lim_{m\to\infty}Q_k^{B_1}(z_m)=\lambda_k(B_1).
    \end{equation}
    By \eqref{lim of Cj}, \eqref{ineq1}, \eqref{ineq2} and \eqref{ineq3} we conclude that
    \[
    F_k(\Omega)\le F_k(B_1),
    \]
    which is equivalent to \eqref{superresult} by applying the affine invariance.

    In what follows, we verify the equality condition. If $\Omega$ is an ellipsoid centered at $0$, then by affine invariance the equality in \eqref{superresult} holds. Conversely, suppose $\lambda_k(\Omega)=\lambda_k(B_\Omega)$. Then the equality condition in \eqref{ineq2} ensures that $\Omega$ is an ellipsoid centered at $0$. This finishes our proof.
\end{proof}

\section{Proof of Theorem \ref{main result 2}}\label{Proof of Theorem 1.2}
We begin to prove Theorem \ref{main result 2}.
\begin{proof}
Fix $\epsilon\in(0,1/2)$, and set
\begin{gather*}
    a_\epsilon=\frac{2\log(4n)}{\epsilon},\quad \Phi_\epsilon(x)=\sum_{i=1}^n \left(e^{a_\epsilon(x_i-1)}+e^{a_\epsilon(-x_i-\epsilon)}\right),\quad
    \Omega_\epsilon=\{x\in\mathbb{R}^n:~\Phi_\epsilon(x)<1\}.
\end{gather*}
Clearly 
\[
(-\frac\epsilon 2,\frac12)^n\subset\Omega_\epsilon\subset(-\epsilon,1)^n,
\]
so $0$ is an interior point of $\Omega_\epsilon$. The gradient of $\Phi_\epsilon$ is
\[
D\Phi_\epsilon(x)=a_\epsilon\left(e^{a_\epsilon(x_1-1)}-e^{a_\epsilon(-x_1-\epsilon)},\dots,e^{a_\epsilon(x_n-1)}-e^{a_\epsilon(-x_n-\epsilon)}\right).
\]
The unique point at which $D\Phi_\epsilon$ vanishes is 
\[
x_0=(\frac{1-\epsilon}2.\dots,\frac{1-\epsilon}2).
\]
Since
\[
\Phi_\epsilon(x_0)=2ne^{-\frac12a_\epsilon(1+\epsilon)}<1,
\]
we deduce that $1$ is a regular value of $\Phi_\epsilon$. Hence, the regular value theorem implies that $\partial\Omega_\epsilon$ is a smooth $n-1$ dimensional hypersurface. 

We will prove $\Omega_\epsilon$ is uniformly convex. Fix $x\in\partial\Omega_\epsilon$. The unit outward normal vector at $x$ is 
\[
\nu(x)=\frac{D\Phi_\epsilon(x)}{|D\Phi_\epsilon(x)|}.
\]
For any $\tau\in T_x(\partial\Omega_\epsilon)$, let $\gamma:(-\delta,\delta)\to\partial\Omega_\epsilon$ be a curve satisfying $\gamma(0)=x$, $\gamma'(0)=\tau$. Differentiate in the equation $\Phi_\epsilon(\gamma(t))=1$ twice:
\[
D\Phi_\epsilon(x)\cdot \gamma''(0)+\tau^TD^2\Phi_\epsilon(x)\tau=0.
\]
Thus, we obtain
\[
-\nu(x)\cdot\gamma''(0)=\frac{\tau^TD^2\Phi_\epsilon(x)\tau}{|D\Phi_\epsilon(x)|}.
\]
To show all the principal curvatures of $\Omega_\epsilon$ are positive, it suffices to show the minimal eigenvalue of $D^2\Phi_\epsilon/|D\Phi_\epsilon|$ has a lower bound. Note that
\[
D^2\Phi_\epsilon(x)=\operatorname{diag}_{i=1}^n\left[a_\epsilon^2\left(e^{a_\epsilon(x_i-1)+e^{a_\epsilon(-x_i-\epsilon)}}\right)\right],
\]
and that
\[
e^{a_\epsilon(x_i-1)+e^{a_\epsilon(-x_i-\epsilon)}}\ge2\sqrt{e^{a_\epsilon(-1-\epsilon)}}.
\]
Therefore, we obtain $D^2\Phi_\epsilon(x)/|D\Phi_\epsilon(x)|\ge c_\epsilon I_n$, which ensures that $\Omega_\epsilon$ is uniformly convex. From the argument above, we conclude that $\Omega_\epsilon\in\mathcal{E}$.

By \eqref{f circ}, for any $w\in\mathcal{C}_0(\Omega_\epsilon)$, the inequality
\[
-w(x)((-w)^\circ(y))\le 1-x\cdot y\quad \text{for all }x\in\Omega_\epsilon,~y\in\Omega_\epsilon^\circ
\]
holds. It follows that
\[
\int_{\Omega_\epsilon}(-w(x))^{n+k+1}~dx\le (-w)^\circ(y)^{-n-k-1}\int_{\Omega_\epsilon}(1-x\cdot y)^{n+k+1}~dx\quad\text{for all }y\in\Omega_\epsilon^\circ.
\]
Integrating again over $y\in\Omega_\epsilon^\circ$ and applying Proposition \ref{polar transformation}, we obtain
\begin{equation}\label{double int}
\lambda_k(\Omega_\epsilon)=\inf_{w\in\mathcal{C}_0(\Omega_\epsilon)}Q_k^{\Omega_\epsilon}(w)\ge\int_{\Omega_\epsilon^\circ}\frac{dy}{\int_{\Omega_\epsilon}(1-x\cdot y)^{n+k+1}~dx}.
\end{equation}
For $t>1$, define
\[
A_t=\left\{z\in\mathbb{R}^n:~z_i>0\text{ for each }i, 1<\sum_{i=1}^nz_i<t\right\}.
\]
If $y\in -A_{\frac1{2\epsilon}}$, then we have
\[
x\cdot y<\epsilon\sum_{i=1}^n(-y_i)<\frac12,
\]
which yields $y\in\Omega_\epsilon^\circ$. Thus, $-A_{\frac1{2\epsilon}}$ is a subset of $\Omega_\epsilon^\circ$. By \eqref{double int}, we deduce
\begin{align}\label{abc}
\lambda_k({\Omega_\epsilon})&\ge\int_{-A_{\frac1{2\epsilon}}}\frac{dy}{\int_{\Omega_\epsilon}(1-x\cdot y)^{n+k+1}~dx} \nonumber \\
&=\int_{A_{\frac1{2\epsilon}}}\frac{dz}{\int_{\Omega_\epsilon}(1+x\cdot z)^{n+k+1}~dx} \nonumber \\
&\ge \int_{A_{\frac1{2\epsilon}}}\frac{dz}{\int_{\Omega_\epsilon}(1+\sum_{i=1}^nz_i)^{n+k+1}~dx} \nonumber \\
&\ge\int_{A_{\frac1{2\epsilon}}}2^{-n-k-1}\left(\sum_{i=1}^nz_i\right)^{-n-k-1}|\Omega_\epsilon|^{-1}~dz \nonumber \\
&\ge 2^{-2n-k-1}\int_{A_{\frac1{2\epsilon}}}\left(\sum_{i=1}^nz_i\right)^{-n-k-1}~dz.
\end{align}
Since the volume of the simplex $\{z\in\mathbb{R}^n:~z_i>0\text{ for each }i, \sum_{i=1}^nz_i<t\}$ is $t^n/n!$, we apply coarea formula to \eqref{abc}:
\[
\lambda_k({\Omega_\epsilon})\ge \frac{2^{-2n-k-1}}{(n-1)!}\int_1^{\frac1{2\epsilon}}r^{(n-1)-(n+k+1)}~dr=\frac{2^{-2n-k-1}}{(n-1)!}\int_1^{\frac1{2\epsilon}}r^{-k-2}~dr.
\]
This finishes our proof.
\end{proof}

\section*{AI statement}
During the preparation of this manuscript, the authors utilized ChatGPT to assist in exploring viable research paths and validating technical details. The authors accept full responsibility for all content of the manuscript.

\section*{Acknowledgment}
F. Jiang has been supported by the National Natural Science Foundation of China (No. 12271093) and the Jiangsu Provincial Scientific Research Center of Applied Mathematics (Grant No. BK20233002).

\end{document}